\documentclass{article}
\usepackage{amsmath,amsfonts,amssymb,amsthm,bbm,latexsym,mathrsfs}
\usepackage{graphicx,color,epsfig,fancyhdr,dsfont}
\usepackage{enumerate}
\usepackage{hyperref}
\usepackage{indentfirst}
\usepackage{amsmath,amscd}
\usepackage{caption}
\usepackage{graphicx, subfig}
\usepackage[all]{xy}
\usepackage{enumitem}

\newtheorem{definition}{Definition}
\newtheorem{lemma}[definition]{Lemma}
\newtheorem{theorem}[definition]{Theorem}
\newtheorem{coro}[definition]{Corollary}
\newtheorem{prop}[definition]{Proposition}
\newtheorem{example}[definition]{Example}

\newcommand{\M}{\mathbb{M}}
\newcommand{\Ocal}{{\mathcal O}}
\newcommand{\PP}{{\mathbb P}}
\newcommand{\Z}{{\mathbb Z}}
\newcommand{\Q}{{\mathbb Q}}
\newcommand{\eq}{{\mathrm{eq}}}
\DeclareMathOperator{\tp}{tp}
\DeclareMathOperator{\acl}{acl}
\DeclareMathOperator{\dcl}{dcl}
\DeclareMathOperator{\Aut}{Aut}
\DeclareMathOperator{\st}{st}
\DeclareMathOperator{\cl}{cl}
\DeclareMathOperator{\Int}{int}
\DeclareMathOperator{\GL}{GL}
\DeclareMathOperator{\End}{End}
\DeclareMathOperator{\Ad}{Ad}
\DeclareMathOperator{\Tr}{Tr}
\DeclareMathOperator{\Mat}{Mat}
\DeclareMathOperator{\Core}{Core}
\DeclareMathOperator{\Zcl}{Zcl}
\newcommand{\dif}{\mathrm d}
\newcommand{\arx}[1]{\href{https://arxiv.org/abs/#1}{arXiv:#1}}

\begin{document}
\title{dfg–fsg decompositions and dfg components
in P-minimal fields with definable Skolem functions}

\author{Zhentao Zhang}
\date{}
\maketitle

\begin{abstract}
Let $G$ be a group definable in a P-minimal field with definable Skolem functions. We
prove that $G$ has fsg if and only if it is definably compact. If $G$ is definably amenable, it is an extension of an fsg group by a normal dfg subgroup. For arbitrary $G$, the dfg subgroups $H$ of maximum dimension are exactly those for which $G/H$ is definably compact. Every
dfg subgroup is almost contained in a conjugate of such an $H$, and $N_G(H^0)$ is the largest
definably amenable definable subgroup containing $H$.
\end{abstract}

\section{Introduction}

Pillay, Yao and Zhang proved that every definably amenable group
over a $p$-adically closed field admits a dfg--fsg decomposition
\cite[Theorem~8.8]{PYZ}. We extend this result and their description
of dfg components to $P$-minimal fields with definable Skolem
functions. These include $p$-adic fields with restricted analytic
functions \cite{CluckersAnalytic,CD}. Two issues arise in passing
to expansions. A definable group need not be open in its Zariski
closure even when it is linear, and the theory need not have a
model on a locally compact field.

Fix a complete one-sorted $P$-minimal theory $T$ with definable
Skolem functions. The field reduct is elementarily equivalent to a
finite extension $F$ of $\Q_p$, and in every model every definable
subset of the field in one variable is semialgebraic. Work in a
sufficiently saturated and strongly homogeneous monster $\M\models T$.
By a \emph{definable set} we mean a subset of a finite Cartesian power of the field definable with parameters.
An interpretable set is \emph{realizable} if it admits
an interpretable bijection with a definable set. 

A definable group $G$ is \emph{definably amenable} if its definable
subsets carry a left-invariant finitely additive probability measure.
It has \emph{dfg} if some global complete type on $G$ has all its
left translates definable over a common small model. Replacing
definability over that model by finite satisfiability in it gives
\emph{fsg}. These conditions are evaluated in $\M$.

\begin{theorem}\label{allcompact}
A definable group has fsg if and only if it is definably compact.
In particular, every definably compact group is definably amenable.
\end{theorem}

For bounded matrix groups the proof uses the congruence filtration
and works even without Skolem functions (Section~\ref{compact-section}).

For subgroups $D,H\leq G$ we write $D\leq^* H$ if
$[D:D\cap H]<\infty$ and say that $D$ is \emph{almost contained}
in $H$. If also $H\leq^*D$, the subgroups are \emph{commensurable}.
A \emph{dfg component} of $G$ is a definable dfg subgroup of maximum
dimension. We write $r(G)$ for this dimension.
We call a series $\{1_G\}=H_0\lhd\cdots\lhd H_s\leq G$ of definable
subgroups a \emph{growth chain} \cite{Zhang} if each $H_{i+1}/H_i$
is realizable, one-dimensional and definably non-compact. We allow
$s=0$ and require normality only between consecutive terms.

\begin{theorem}\label{main}
Let $G$ be a definably amenable group defined over $M\models T$.
There is an $M$-definable exact sequence
\[
  1\longrightarrow H\longrightarrow G
    \xrightarrow{\rho} C\longrightarrow 1
\]
where $H$ has dfg and $C$ has fsg. Moreover, $H$ is the endpoint
of an $M$-definable growth chain, and $D\leq^*H$ for every
definable dfg subgroup $D$ of $G$, allowing arbitrary parameters.
\end{theorem}

To construct the chain we need the following extension of the
definable-group case of \cite[Theorem~4.1]{AGJ}. We first prove it
in dimension one using cell preparation, then deduce the general
case from Theorem~\ref{main}.

\begin{theorem}\label{orbit-main}
If a definable group with dfg acts definably on a definable set, then
the orbit space is realizable.
\end{theorem}

For arbitrary $G$ we obtain the following extension of
\cite[Sections~6 and~8]{PYZ}.

\begin{theorem}\label{components-main}
Let $G$ be any definable group.
\begin{enumerate}
\item For a definable dfg subgroup $H$ of $G$, the following are
equivalent.
\begin{enumerate}[label=\textup{(\alph*)}]
\item $H$ is a dfg component of $G$.
\item $H$ is maximal among definable dfg subgroups under $\leq^*$.
\item $G/H$ is definably compact in the quotient topology.
\end{enumerate}
If $G$ is defined over a model $M$, a component and a realization
of its homogeneous space can be chosen over $M$.
\item If $H$ is a component and $D\leq G$ is definable with dfg,
then $D\leq^* gHg^{-1}$ for some $g\in G$. In particular any two
components are commensurable after conjugation.
\item In a definable exact sequence
$1\to A\to G\xrightarrow{\theta} B\to1$, every component $H$ of $G$
induces components $A\cap H$ of $A$ and $\theta(H)$ of $B$. Thus
$r(G)=r(A)+r(B)$.
\end{enumerate}
\end{theorem}

Maximality in (i)(b) means that $H\leq^*D$ implies $D\leq^*H$ for every
definable dfg subgroup $D$. In Section~\ref{last-section} we identify
$N_G(H^0)$ as the largest definably amenable definable subgroup
containing a component $H$. Here $H^0$ is the intersection of the
definable subgroups of finite index in $H$. All uniformity results
concern the fixed theory $T$.

\section{Preliminaries}\label{top-section}

Write $v$ for the valuation, normalized so that the least positive
value is $1$, and put $\Gamma=v(\M^\times)$ and
$\Ocal=\{x:v(x)\geq0\}$. For tuples use the minimum of the
coordinate valuations, with $v(0)=+\infty$. The induced structure
on $\Gamma$ is Presburger \cite[Theorem~6]{Cluckers}. In particular
every nonempty definable subset of $\Gamma$ bounded below has a least element.

We use the valuation topology on affine spaces. Dimension is given
by coordinate projections with nonempty interior. It agrees with
$\acl$-dimension, is definable in families and is additive on fibers
of constant dimension. A type has the least dimension of a definable
set in it. zero-dimensional definable sets are finite. Definable maps
are generically continuous, and for nonempty definable $Y$ we have
$\dim(\cl(Y)\setminus Y)<\dim Y$ \cite{CDL,Johnson}.

By definable Skolem functions, every projection of a real definable
set has a definable section over its image. For data over a model
$M$ we can choose the section over $M$ by elementarity. We take
$\M$ large enough that the global types in a fixed finite tuple
definable over any given small model form a small set. A definable
subgroup of bounded index (index smaller than the saturation
cardinal) then has finite index.

The theory is dp-minimal \cite[Remark~7.5]{Johnson}. We use standard
facts about NIP and dp-rank \cite{Simon}. Both dfg and fsg imply
definable amenability by the bounded orbit criterion
\cite[Theorem~3.12]{CS}. Definable amenability, dfg and fsg pass to definable
homomorphic images. They are also preserved under extensions by
\cite[Lemma~4.4]{CP}, \cite[Theorem~B.6]{JY-2} and
\cite[Proposition~4.5]{HPP}, respectively. For fsg we also use
the extension result in $T^\eq$, after naming parameters.

\subsection{Groups and homogeneous spaces}

A definable topological space is \emph{definably compact} if every
definable downward directed family of nonempty closed subsets has
nonempty intersection. In affine space this is equivalent to being
closed and bounded \cite[Proposition~2.6]{Johnson}.
Definable compactness is preserved by finite products, finite unions,
closed definable subsets and continuous definable images. In a Hausdorff
space a definably compact definable subset is closed.

We give groups their canonical definable topology
\cite[Theorems~7.12--7.13 and~7.18--7.19]{Topology}, applicable
since $P$-minimal fields are visceral. This topology is Hausdorff.
Definable homomorphisms are continuous, products carry the product topology,
and definable subgroups are closed with the induced topology.
There is a finite definable atlas with locally closed chart domains.
Indeed the cells in \cite[Definition~5.4]{Topology} are graphs of
continuous finite correspondences over open sets, up to coordinate
permutation. Such graphs are relatively closed over their bases.
The frontier inequality and generic continuity therefore apply
in charts.

A surjective definable homomorphism $\pi:G\to L$ is open.
At a continuity point $y$ of a definable section $s$, the map
$z\mapsto s(y)^{-1}s(z)$ lifts $z\mapsto y^{-1}z$ continuously
at $y$. Thus a realizable group quotient carries the quotient topology.

A \emph{$\Gamma$-exhaustion} of $G$ is an increasing definable family
$(E_\gamma)_{\gamma\in\Gamma}$ of symmetric definably compact open
sets that cover $G$ and form a neighborhood basis at $1_G$.
Following \cite[Section~2]{JY-1}, in each locally closed chart
domain $D$ take, for $\gamma\geq0$,
\[
 D_\gamma=\{x\in D:v(x)\geq-\gamma,\ 
       (\forall y\in\cl(D)\setminus D)\ v(x-y)<\gamma\}.
\]
These sets are clopen in $D$, closed and bounded in affine space,
and exhaust $D$. Indeed the excluded union of balls of fixed
radius is clopen and contains $\cl(D)\setminus D$.
Take the union of the chart images of $D_\gamma$, their inverses
and a fixed symmetric definably compact open neighborhood of $1_G$.
For negative indices use shrinking closed balls
in an identity chart inside this neighborhood, intersected with
their inverses.

A set is \emph{bounded} if it lies in some $E_\gamma$. Definable
compactness implies boundedness by the directed open cover property.
Thus boundedness is independent of the exhaustion and is preserved
by products, inversion and translation. For closed definable sets
it is equivalent to definable compactness.

For any definable $H\leq G$ the projection $G\to G/H$ is open,
and $G/H$ is Hausdorff since $H$ is closed. We allow interpretable
quotients, indexing definable families by field representatives.
The images of the $E_\gamma$ form a directed cover by definably
compact open sets. Hence
\begin{equation}\label{bounded-cosets}
 G/H\text{ is definably compact}
 \iff G=E_\gamma H \text{ for some }\gamma.
\end{equation}
Equivalently, $G=XH$ for some definably compact definable $X$.
Multiplying two such sets shows transitivity along subgroup chains.
If $\theta:G\to B$ is a definable
surjective homomorphism, every definably compact subset of $B$
lies in some $\theta(E_\gamma)$ by openness. Thus compactness in
\eqref{bounded-cosets} lifts from $B/L$ to $G/\theta^{-1}(L)$.
In particular definable compactness is preserved under extensions.

\begin{lemma}\label{compact-families}
In a fixed definable family of groups the canonical topologies have
uniformly definable bases, and definable compactness is a definable
condition on the parameters.
\end{lemma}

\begin{proof}
For fixed chart formulas the atlas conditions are first order.
Require locally closed domains, injective charts covering the group,
open overlaps with homeomorphic transitions, and continuity of
the group operations in charts. These conditions give a definable
semimanifold group topology, which is canonical by
\cite[Theorem~7.13]{Topology}. Quantifying the chart parameters
gives a cover of the family in every model. By compactness finitely
many lists suffice. All valid charts together supply a uniform basis.
For each list the exhaustion above is uniform after specifying the
identity chart and a small ball. The condition $G=E_\gamma$ for
some $\gamma$ therefore defines compactness in the family.
\end{proof}

\subsection{Specialization}

Let $\bar \M\succ\M$ be $|\M|^+$-saturated and strongly homogeneous.
Write $\Gamma_{\M}=\Gamma$ when comparing values in $\bar \M$ with those in $\M$.
For a definable space $X$, a point of $X(\bar \M)$ is
\emph{infinitesimally close} to $c\in X(\M)$ if it belongs to the
interpretation of every $\M$-definable neighborhood of $c$.

\begin{lemma}\label{st}
Let $X$ be a definably compact definable subset of affine space
or of a definable group.
If $a\in X(\bar \M)$ and $\tp(a/\M)$ is definable, there is a unique
$\st(a)\in X(\M)$ infinitesimally close to $a$.
If the space and the type are defined over $M\preceq\M$, then
$\st(a)\in X(M)$. The standard parts vary definably in uniformly
definable families of types.
\end{lemma}

\begin{proof}
In the affine case consider one coordinate $a_i$. The family of
$\M$-balls containing $a_i$ in $\bar \M$ is definable by the definition
of the type. It is nested and nonempty. The set of radii, written as
valuation thresholds, has no maximum, since every ball splits into
finitely many balls at the next level. By Presburger arithmetic the
thresholds are cofinal in $\Gamma_{\M}$. Definable compactness inside
one ball gives a unique point $c_i$ in their intersection. Then
$v(a_i-c_i)>\Gamma_{\M}$, meaning that the value exceeds every
element of $\Gamma_{\M}$. Closedness gives $(c_i)_i\in X$.

In a group the chart images of $D_\gamma$ cover $X$ at some
common level by definable compactness. Intersect them with $X$
and apply the affine case on a piece containing $a$. Hausdorffness
gives uniqueness. The condition that every basic neighborhood of
a point belongs to the type is definable uniformly in the definitions
of the type. This also proves the assertion over $M$.
\end{proof}

We use the same conclusion for projective space, which is covered by
finitely many definably compact pieces obtained by normalizing a
coordinate of least valuation to $1$. Standard parts commute with
continuous definable maps wherever both sides are defined. If
$a\in Y(\bar \M)$ for a $\M$-definable set $Y$ and $\st(a)$ exists,
then $\st(a)\in\cl(Y)(\M)$, by elementarity.

\subsection{The adjoint homomorphism}

The same homomorphism reduces both the compactness theorem and
the decomposition theorem to questions about linear groups.

\begin{prop}\label{adjoint}
For every definable group $G$ of dimension $n>0$ there is a definable
homomorphism $\Ad:G\to\GL_n(\M)$ such that $A=\ker\Ad$ satisfies
$[A:Z(A)]<\infty$.
\end{prop}

\begin{proof}
By \cite[Lemmas~8.1, 8.3 and~8.4]{Johnson} we may embed the
underlying set in $\M^n$, replace the law by $xa^{-1}y$ at a
suitable $a$ and take a small ball subgroup $U$ around the new
identity on which multiplication is strictly differentiable.
This change of law gives an isomorphic group. Inversion is strictly
differentiable after shrinking $U$, by the inverse function theorem
applied to $(x,y)\mapsto(x,xy)$ at the identity
\cite[Theorem~5.19]{Johnson}.

For $g\in G$ put $U_g=U\cap g^{-1}Ug$. Every nonempty fiber of
multiplication on $U\times g^{-1}Ug$ is in definable bijection
with $U_g$, so $\dim U_g=n$. It has interior in $U$ and is open
by translation. The homomorphism $c_g:U_g\to U$, $x\mapsto gxg^{-1}$,
is strictly differentiable on a nonempty open set
\cite[Theorem~5.15]{Johnson}, hence everywhere by translation.
The chain rule on germs at $1_G$ gives a homomorphism
$\Ad(g)=\dif(c_g)_{1_G}$ into $\GL_n(\M)$, definable by the
limit condition.

For $g\in A$ consider $f_g:U_g\to U$ given by
$f_g(x)=xgx^{-1}g^{-1}$. Its differential at the identity is
$I-\Ad(g)=0$, since multiplication has differential $(X,Y)\mapsto X+Y$
at $(1_G,1_G)$ and inversion has differential $-I$ at $1_G$.
The identity
\[
 f_g(xy)=xf_g(y)x^{-1}f_g(x)
\]
then gives $\dif(f_g)_x=0$ at every $x\in U_g$ by differentiating
in $y$ at $1_G$.

If the image of $f_g$ were infinite, some coordinate projection of
it would contain an open ball $B$. By Skolem functions there would
be a definable $s:B\to U_g$ with $\operatorname{pr}_i f_g s=\mathrm{id}_B$.
Differentiating at a point of strict differentiability of $s$ gives
a contradiction. Hence $f_g$ has finite image. Its fibers are
cosets of $U_g\cap C_G(g)$, so $\dim C_G(g)=n$. The full conjugacy
class of $g$ in $G$ is consequently a zero-dimensional definable set and
is finite.

Thus $[A:C_A(g)]$ is finite for every $g\in A$, with a common finite
bound by saturation. By Baldwin--Saxl \cite{Simon}, every finite
intersection of these centralizers is the intersection of at most
a fixed number of them. The indices of all finite intersections are
therefore bounded by a fixed integer. One of maximal index is contained
in every $C_A(g)$ and hence equals $Z(A)$.
\end{proof}

\section{Definably compact groups}\label{compact-section}

Every infinite definable group has a definable open subgroup with fsg
\cite[Theorem~8.5]{Johnson}. Such a subgroup can have infinite index
even in a definably compact group. For example, $t\Ocal$ has infinite
index in $(\Ocal,+)$ if $t\ne 0$ and $v(t)>n$ for all standard $n$.
We first treat the linear case of Theorem~\ref{allcompact}.

\begin{theorem}\label{compact-matrix}
In any $P$-minimal field, every definable subgroup of $\GL_m(\Ocal)$ has fsg.
\end{theorem}

\subsection{Standard balls}

Put $e=v(p)$ and write $\Ocal_F$ for the valuation ring of $F$.
By saturation we may embed $F$ elementarily
in the ring reduct of $\M$. The finite rings $\Ocal/p^n\Ocal$ and
$\Ocal_F/p^n\Ocal_F$ then agree for each standard $n\geq1$.
Completeness of $F$ gives the coordinatewise residue map
\[
 \st_F:\Ocal\longrightarrow\Ocal_F,\qquad
 \ker\st_F=\bigcap_{n\geq1}p^n\Ocal .
\]
Only standard integer levels enter $\st_F$. We use $\st$ as in
Lemma~\ref{st} for specialization over the whole monster. A \emph{standard ball}
is a coset of $p^n\Ocal^r$ in $\Ocal^r$ for a standard $n\geq0$.

\begin{lemma}\label{balls}
\leavevmode
\begin{enumerate}
\item If $Y\subseteq\Ocal$ is definable and $\st_F(Y)$ is infinite,
then $Y$ contains a standard ball. In particular $\st_F(Y)$ has
interior in $F$.
\item Every finite definable cover of $\Ocal^r$ has a member
containing a standard ball.
\end{enumerate}
\end{lemma}

\begin{proof}
Describe $Y$ by semialgebraic quantifier elimination with power
predicates \cite{PR}. Normalize each nonzero polynomial by a
coefficient of least valuation, keeping the scalar separately.
The normalized polynomials have nonzero standard parts over $F$.
Choose $c\in\st_F(Y)$ avoiding their finitely many roots.
On a sufficiently small standard ball about $c$ each normalized
value has the same valuation as at $c$, and its ratio to the value
at $c$ lies in $1+p^n\Ocal$ for any prescribed standard $n$.
By Hensel's lemma all power predicates in the description of $Y$
are therefore constant on this ball. It meets $Y$ since it contains
the whole fiber over $c$, proving (i) and the unary case of (ii).

For the induction step let $X_1,\ldots,X_s$ cover $\Ocal^r$.
For each $i$ and every standard ball $B\subseteq\Ocal$ form
\[
  \{x\in\Ocal^{r-1}:\{x\}\times B\subseteq X_i\}.
\]
These sets cover $\Ocal^{r-1}$ by the unary case. There are only
countably many standard balls, so saturation gives a finite subcover.
Use induction and take a product of balls, shrinking to a common
radius. The case $r=0$ is immediate.
\end{proof}

\begin{lemma}\label{ball-fsg}
Let $\eta:\Ocal^r\to Q$ be a definable surjection onto an
interpretable group. If left translations permute the images
of standard balls of each fixed radius, then $Q$ has fsg.
\end{lemma}

\begin{proof}
Every finite definable cover of $Q$ has a member containing the
image of a standard ball, by Lemma~\ref{balls}. Thus the complements
of all definable subsets containing no such image have the finite
intersection property. Extend them to a global complete type.
Every set in any left translate of this type contains the image
of a standard ball. Each standard ball meets any elementary
submodel, since the corresponding residue quotient is finite.
A small model containing the parameters of $\eta$ and of the
interpretation of $Q$ therefore witnesses fsg.
\end{proof}

\subsection{The congruence filtration}

Fix a definable subgroup $L\leq\GL_m(\Ocal)$ and identify matrices
with tuples of length $N=m^2$. For $\alpha\in\Gamma$, $\alpha\geq2$,
put
\[
  \mathfrak a_\alpha=\{x\in\Ocal:v(x)\geq e\alpha\},\qquad
  L_\alpha=L\cap (I+\Mat_m(\mathfrak a_\alpha)).
\]
These subgroups are normal in $L$, and $L_2$ has finite index in $L$.
We use $\mathfrak a_\infty=0$ and $L_\infty=\{I\}$.
An index in $\Gamma$ may be nonstandard. The factor $e$ in the
definition of $\mathfrak a_\alpha$ gives
$\mathfrak a_{\alpha+1}=p\mathfrak a_\alpha$ also in the ramified
case.

For $s\in \M^\times$ of value $e\alpha$ define
\[
 D_s=\{(g-I)/s:g\in L_\alpha\}\subseteq\Ocal^N,\qquad
 W_s=D_s\bmod p\Ocal^N\subseteq(\Ocal/p\Ocal)^N.
\]
The rule $g\mapsto (g-I)/s\bmod p$ is a homomorphism to the
additive group with kernel $L_{\alpha+1}$. In particular
\[
 d_\alpha=[L_\alpha:L_{\alpha+1}]=|W_s|.
\]
We use the full ring $\Ocal/p\Ocal$, which need not be a field.

\begin{lemma}\label{monotone}
The function $\alpha\mapsto d_\alpha$ is nondecreasing. Its domain splits
into finitely many definable intervals of constancy
$[a,b)$, the last with $b=\infty$.
\end{lemma}

\begin{proof}
For $X\in D_s$ the binomial formula gives
\[
 \frac{(I+sX)^p-I}{ps}
   = X+\sum_{j=2}^{p}\frac{\binom pj}{p}s^{j-1}X^j
   \equiv X\pmod{p\Ocal}.
\]
Indeed $v(s)\geq2e$, so even the last summand is divisible by $p$,
including when $p=2$. Hence $W_s\subseteq W_{ps}$.
The possible indices belong to a fixed finite set and are definable
by counting classes up to that bound. The least-element property
of $\Gamma$ turns the adjacent inequalities into monotonicity on
the entire domain, and supplies the endpoints of the intervals.
\end{proof}

The next lemma turns an additive subgroup over $\Z_p$ into a
lattice over $\Ocal_F$.

\begin{lemma}\label{lattice}
Let $D\subseteq\Ocal^N$ be definable. Suppose $Z=\st_F(D)$ is a closed
additive subgroup of $\Ocal_F^N$ satisfying
\[
  Z\cap p\Ocal_F^N=pZ.
\]
Then $Z=V\cap\Ocal_F^N$, where $V$ is the $F$-linear span of $Z$.
For $r=\dim_F V$, some projection to $r$ coordinates induces a
bijection of $Z$ onto $\Ocal_F^r$ and a bijection of its reduction
modulo $p$ onto $(\Ocal_F/p\Ocal_F)^r$.
\end{lemma}

\begin{proof}
Let $U$ be the $\Q_p$-linear span of $Z$. If $U$ is proper in $V$,
take a nonzero $\Q_p$-linear functional on $V$ vanishing on $U$.
By nondegeneracy of the trace pairing it has the form
$\Tr_{F/\Q_p}\circ\ell$ for an $F$-linear form $\ell$ on $V$.
Extend $\ell$ to $F^N$ and multiply by a power of $p$ so its
coefficients lie in $\Ocal_F$. The subgroup $\ell(Z)$ is nonzero
since $Z$ spans $V$ over $F$, and hence is infinite. On the other
hand,
\[
 \ell(Z)=\st_F(\ell(D))\subseteq \ker\Tr_{F/\Q_p}.
\]
The right side has empty interior, contradicting
Lemma~\ref{balls}(i). Thus $U=V$.

Closedness makes $Z$ a $\Z_p$-submodule. It contains the $\Z_p$-span
of a $\Q_p$-basis of $V$ and hence contains $p^n(V\cap\Ocal_F^N)$ for
some standard $n$. The stated equality with $pZ$ allows division
by $p$ inside $Z$ whenever the quotient is integral. Iteration gives
$Z=V\cap\Ocal_F^N$.

Choose a matrix whose columns form an $F$-basis of $V$ and select
$r$ rows giving a nonzero minor of least valuation. The corresponding
coordinate projection identifies $V$ with $F^r$, with inverse
having integral entries by Cramer's rule. This gives both bijections,
including the trivial case $r=0$.
\end{proof}

\begin{prop}\label{aligned}
Suppose $d_\alpha$ is constant on $[a,b)$, with $b=\infty$ or
$b-a$ larger than every standard integer. There is a coordinate
projection $P:\M^N\to \M^r$ such that
\[
  P:W_s\longrightarrow(\Ocal/p\Ocal)^r
\]
is bijective for every $\alpha\in[a,b)$ and every $s$ of value
$e\alpha$.
\end{prop}

\begin{proof}
Choose $\delta$ in the interval with $\delta>n$ and $\delta+n<b$
for all standard $n$, using saturation. Take $s$ of valuation
$e\delta$ and set $Z=\st_F(D_s)$. This set is closed in $\Ocal_F^N$.
Indeed a point in its closure can be matched modulo every standard
$p^n$ by elements of $D_s$, hence by one element simultaneously
by saturation. The identity
\[
 (I+sX)(I+sY)=I+s(X+Y+sXY)
\]
and the corresponding inverse identity make $Z$ an additive group
since $\st_F(s)=0$.

We verify the hypothesis of Lemma~\ref{lattice}. Write
$Z_1=\st_F(D_{ps})$. The binomial formula above gives $Z\subseteq Z_1$,
since the error terms now have zero standard part. For every
standard $n\geq1$ the number of residues of $Z$ modulo $p^n$ equals
\[
 [L_\delta:L_{\delta+n}]
   =d_\delta^n
   =[L_{\delta+1}:L_{\delta+n+1}],
\]
which is the number for $Z_1$. Here two elements of $L_\delta$
have the same normalized residue exactly when their quotient lies
in $L_{\delta+n}$, since both matrices and their inverses are
integral. The closed sets $Z,Z_1$ therefore coincide. Moreover
\[
 D_s\cap p\Ocal^N=pD_{ps},\qquad
 Z\cap p\Ocal_F^N=pZ_1=pZ,
\]
where the second identity uses that reduction modulo $p$ commutes
with standard part. In particular $Z\bmod p$ and $W_s$ coincide
under the identification of the two finite residue rings.
Lemma~\ref{lattice} now supplies $P$ at $\delta$.

For fixed $P$ this bijectivity is a definable condition on
$\alpha$, independent of $s$ since replacing $s$ multiplies $W_s$
by a unit. At adjacent indices $W_s=W_{ps}$ by inclusion and
equality of cardinalities. Thus the condition holds throughout
$[a,b)$ by definable induction in both directions from $\delta$.
\end{proof}

\begin{proof}[Proof of Theorem~\ref{compact-matrix}]
It suffices to prove fsg for $L_a/L_b$ on each interval of
Lemma~\ref{monotone}, by closure under extensions in $T^\eq$ and $[L:L_2]<\infty$.
For standard finite length the quotient is finite. Otherwise take
$P$ from Proposition~\ref{aligned} and $t$ with $v(t)=ea$. Put
\[
  u(g)=P((g-I)/t)\quad(g\in L_a),\qquad
  J_\gamma=t^{-1}\mathfrak a_\gamma\quad(a\leq\gamma\leq b).
\]
We claim that $u$ induces a bijection of sets
\begin{equation}\label{coordinates}
 L_a/L_b\longrightarrow(\Ocal/J_b)^r
\end{equation}
which identifies the partitions into cosets of $L_\gamma$ with
the partitions modulo $J_\gamma$.

If $a\leq\gamma<b$, $v(s)=e\gamma$ and $h=I+sX\in L_\gamma$, then
\[
 u(gh)-u(g)=(s/t)P(gX)\equiv(s/t)P(X)\pmod{J_{\gamma+1}^r}
\]
since $g\equiv I\bmod p$. Bijectivity on $W_s$ identifies the
$L_{\gamma+1}$-cosets in $gL_\gamma$ with the $J_{\gamma+1}^r$-cosets
in $u(g)+J_\gamma^r$. In particular, if $g^{-1}g'\notin L_b$,
take the greatest $\gamma<b$ with $g^{-1}g'\in L_\gamma$.
It exists by the minimum valuation of the nonzero entries of
$g^{-1}g'-I$. The coordinates then agree modulo $J_\gamma^r$ and
differ modulo $J_{\gamma+1}^r$. If $g^{-1}g'\in L_b$ they agree
modulo $J_b^r$. This proves injectivity and the partition assertion
on the image.

For $y\in\Ocal^r$, solvability of $u(g)\equiv y\bmod J_\gamma^r$
in $L_a$ is definable in $\gamma$. It holds at $a$ and passes to
successors by the preceding calculation. It therefore holds for
all $\gamma\in\Gamma$ up to $b$. If $b=\infty$, the solution sets
are nested nonempty closed subsets of the definably compact group
$L_a$, so they have a common point. Here $L_a$ is closed in
$\GL_m(\Ocal)$ by the frontier inequality, since a missing coset
in its closure would have full dimension.

Now compose reduction modulo $J_b^r$ with the inverse of
\eqref{coordinates}. For each standard $n\geq0$, $a+n<b$ and
$J_{a+n}=p^n\Ocal$. Thus the images of standard balls are cosets
of $L_{a+n}/L_b$. Lemma~\ref{ball-fsg} gives fsg.
\end{proof}

\subsection{Passage to arbitrary groups}

\begin{coro}\label{bounded}
Every definably compact linear group has fsg.
\end{coro}

\begin{proof}
Let $L\leq\GL_m(\M)$ be definably compact. Its matrix entries are
bounded since the group topology is the subspace topology.
The set of columns of matrices in $L$ contains the standard basis
and is preserved by $L$. Choose $m$ such columns forming a matrix
$B$ with nonzero determinant of least valuation, using the lower
bound and the least-element property. Every column in the set lies
in $B\Ocal^m$ by Cramer's rule. Thus $B^{-1}LB\leq\GL_m(\Ocal)$,
and Theorem~\ref{compact-matrix} applies.
\end{proof}

We now use definable Skolem functions to handle the kernel of $\Ad$.

\begin{prop}\label{compact-fsg}
A definably compact, definably amenable group $C$ has fsg.
\end{prop}

\begin{proof}
Fix a small model $M$ defining $C$ and its topology. We show that
every left generic definable set $X$ meets $C(M)$. Here left
generic means that finitely many left translates cover $C$.

Write $C=\bigcup_{i=1}^k g_iX$, $O=\Int(X)$ and $n=\dim C$.
If $Y=C\setminus\bigcup_i g_iO$ is nonempty, it has dimension
less than $n$ since $X\setminus O$ lies in the frontier of
$C\setminus X$. In that case the map
\[
 C\times Y^{n+1}\longrightarrow C^{n+1},\qquad
 (x,y_0,\ldots,y_n)\longmapsto(xy_0^{-1},\ldots,xy_n^{-1})
\]
cannot be onto by dimension. Thus some $n+1$ translates of $Y$
have empty intersection. It follows that $O$ is left generic in either case.

For shrinking open identity neighborhoods $B$ in a definable basis,
$X_B=\{x:xB\subseteq O\}$ is closed since its complement is
$(C\setminus O)B^{-1}$. The interiors of the $X_B$ increase to $O$
by continuity of multiplication. Using a fixed finite cover by
translates of $O$ and definable compactness, we obtain a closed
left generic $X_B\subseteq X$.

Write $X_B=\varphi(C;b)$ over $M$ and suppose $m$ translates cover
$C$. A fixed invariant measure assigns mass at least $1/m$ to every
$\varphi(C;b')$ with $b'\equiv_M b$. No more than $m(s-1)$ such
instances can be $s$-inconsistent. Hence the formula, including
membership in $C$, does not divide over $M$, so does not fork
over $M$ \cite[Theorem~1.1]{CK}. Naming $M$ gives property~(D)
by definable Skolem functions. By \cite[Theorem~5 and Proposition~7]{SS}
the formula extends to a global $M$-definable type. Its standard
part belongs to $C(M)$ by Lemma~\ref{st} and to $X_B$ by closedness.

The complements of all left translates of definable subsets of $C$
disjoint from $C(M)$ have the finite intersection property. Otherwise
a finite union of sets disjoint from $C(M)$ would be left generic.
Any complete type containing these complements witnesses fsg.
\end{proof}

\begin{proof}[Proof of Theorem~\ref{allcompact}]
For a positive-dimensional definably compact group $G$ take $\Ad$
as in Proposition~\ref{adjoint}. Its image is definably compact by
continuity and has fsg by Corollary~\ref{bounded}. The kernel is
closed and definably compact. It is virtually abelian, hence
amenable as an abstract group and in particular definably amenable.
Proposition~\ref{compact-fsg} gives fsg for the kernel. Now use
\cite[Proposition~4.5]{HPP}. The finite case is immediate.

Conversely, let $G$ have fsg witnessed over $M$.
By saturation some exhaustion set $E_\gamma$ contains $G(M)$.
Then every translate of the witnessing type contains $E_\gamma$,
so the type contains all left translates of $E_\gamma$.
Pairwise intersection and symmetry give $G=E_\gamma^2$, which is
definably compact.
\end{proof}

\section{One-dimensional types and orbit spaces}\label{codes-section}

\subsection{Coding one-dimensional types}

Fix a small model $M\preceq\M$. We first code germs at a nonzero
infinitesimal, then use these codes to realize orbit spaces.

\begin{lemma}\label{unary}
Let $t\in\bar \M^\times$ have $v(t)>\Gamma_{\M}$. Its type over $\M$ is
determined, among such elements, by its multiplicative power cosets
for all positive integers. This type is $M$-definable. There are at
most $2^{\aleph_0}$ such types, and two of them agreeing over $M$
are equal.
\end{lemma}

\begin{proof}
For each formula $\varphi(z;y)$, classical cell decomposition
\cite[Theorem~D]{CD} gives an integer $n\geq1$ such that each
instance, near zero off zero, is a union of $n$th-power cosets.
Indeed cells with nonzero center impose eventually constant
conditions. At center zero the valuation bounds stabilize and
the remaining congruence and leading digit conditions are constant
on cosets of a fixed finite-index subgroup. A common power subgroup
works for the finitely many cells. The radius may depend on $y$.

The finitely many $n$th-power cosets have representatives in $M$.
For $d\in M^\times$ representing the coset of $t$, the definition
of $\varphi$ in $\tp(t/\M)$ is
\[
 \exists\gamma\in\Gamma\ \forall z\in d(\M^\times)^n\
            (v(z)>\gamma\ \longrightarrow\ \varphi(z;y)).
\]
This gives all the assertions.
\end{proof}

\begin{lemma}\label{germs}
Let $r$ be a global type as in Lemma~\ref{unary}. Let
$(h_b)_{b\in B}$ be an $M$-definable family of partial functions
from the field to the field, with $B$ real and $\operatorname{dom}(h_b)\in r$
for every $b\in B$. There is an $M$-definable map $e:B\to\M^m$
for some $m$ such that, for $t\models r$,
\[
 e(b)=e(c)\quad\Longleftrightarrow\quad h_b(t)=h_c(t).
\]
\end{lemma}

\begin{proof}
By classical cell preparation \cite[Theorem~D]{CD}, on each cell
where $h_b(z)-h_c(z)\ne0$ its valuation has the form
$\beta(b,c)+s\,v(z-\sigma(b,c))$, with $s\in\Q$ fixed on the cell
and $\beta$ in the divisible hull of the value group. For $z=t$ a
nonzero center contributes only a constant. Thus every nonzero
difference satisfies
\[
 v(h_b(t)-h_c(t))=s\,v(t)+\eta,\qquad
 \eta\in\Q\otimes_{\Z}\Gamma_{\M} .
\]
Here $s$ belongs to a fixed finite list $s_1<\cdots<s_m$ and is
unique since $v(t)>\Gamma_{\M}$. Assign slope $+\infty$ to zero.

Write $s_j=k_j/n_j$ with $n_j>0$. Choose $d_j\in M^\times$
such that $t/d_j$ is an $n_j$th power. On that coset choose an
$M$-definable root $z_j(t)$ of $Z^{n_j}=t/d_j$ and set
$u_j(t)=z_j(t)^{k_j}$. Thus $v(u_j(t))=s_j(v(t)-v(d_j))$.

We construct $e_j(b)$ so that two tuples have the same $e_j$-value
exactly when the slope of their difference exceeds $s_j$.
Start with $e_0$ constant. At stage $j$ choose an $M$-definable section
$\tau_j:e_{j-1}(B)\to B$ of $e_{j-1}$. Put
\[
 b_*=\tau_j(e_{j-1}(b)),\qquad
 c_j(b)=\st\left(\frac{h_b(t)-h_{b_*}(t)}{u_j(t)}\right),
 \qquad e_j(b)=(e_{j-1}(b),c_j(b)).
\]
The numerator has slope at least $s_j$. The ratio has definable
type over $\M$ and is infinitesimal at any larger slope. At slope
$s_j$ its valuation belongs to $v(\bar \M^\times)\cap
(\Q\otimes_{\Z}\Gamma_{\M})=\Gamma_{\M}$ by elementarity. Thus it
is bounded over $\M$ and has nonzero standard part in this case.
The neighborhood condition of Lemma~\ref{st} defines $c_j$ over
$M$ even when the bounding ball varies with $b$.

If $e_{j-1}(b)=e_{j-1}(c)$, both computations use the same $b_*$.
Subtracting the two ratios shows that $c_j(b)=c_j(c)$ exactly when
the difference of $h_b$ and $h_c$ has slope greater than $s_j$.
This proves the induction. Dropping the initial constant from $e_m$
gives $e$. If the list is empty we use a constant code.
\end{proof}

\begin{prop}\label{codes}
Every global definable type $q$ in field variables of dimension at
most one has a finite real code over $M$. More precisely, some
$c\in\M^m$ satisfies
\[
 \sigma q=q\quad\Longleftrightarrow\quad \sigma c=c
 \qquad(\sigma\in\Aut(\M/M)).
\]
\end{prop}

\begin{proof}
A realized type is coded by its realization. Otherwise take
$a\models q$ and choose a coordinate $a_i\notin\M$. If $a_i$ belongs
to a $\M$-ball put $c_0=\st(a_i)$ and $t=a_i-c_0$. Otherwise put
$t=a_i^{-1}$. Then $t\ne0$ and $v(t)>\Gamma_{\M}$.
The type $r=\tp(t/\M)$ is $M$-definable by Lemma~\ref{unary}.

Since $\dim(a/\M)=1$, we have $a\in\acl(\M,t)$. A finite definable
fiber in field coordinates can be enumerated by successive Skolem
choices. Thus $a=h_b(t)$ for an $M$-definable family and a field tuple
$b$ from $\M$. Restrict the parameter set to those $b$ for which the
domain belongs to $r$, an $M$-definable condition.

Take the codes of Lemma~\ref{germs} coordinatewise and include $c_0$
in the bounded case. If $\sigma q=q$, the center $c_0$, when present,
is fixed by uniqueness. The normalized parameter $t$ is then recovered
from $a$ by the same coordinate formula before and after applying
$\sigma$. Hence the formulas asserting $a=h_b(t)$ and
$a=h_{\sigma b}(t)$ both belong to $q$ with this substitution.
Their germs agree. Conversely, fixing the code fixes these germs
and hence the image type $h_b(r)$, since $\sigma r=r$.
\end{proof}

\subsection{One-dimensional groups}

\begin{prop}\label{one}
Every one-dimensional definably non-compact group $D$ has dfg.
\end{prop}

\begin{proof}
Take a $\Gamma$-exhaustion of $D$. By Skolem functions choose $f(t)$
outside $E_{v(t)}$ for $t\ne0$. For $t$ as in Lemma~\ref{unary},
the global type of $f(t)$ is definable and avoids every $E_\gamma$
with $\gamma\in\Gamma_{\M}$. Call such a type unbounded. All its left
translates are again definable and unbounded.

There are at most $2^{\aleph_0}$ unbounded global definable types
on $D$. Indeed, take a chart supporting such a type and embed its
domain $Y\subseteq\M^m$ in $\PP^m(\M)$. Its standard part belongs
to the finite frontier $\cl(Y)\setminus Y$, since points of $Y$
have definably compact neighborhoods. Finiteness follows from the
frontier inequality in the affine charts.

In affine coordinates about the chosen frontier point, some coordinate
difference is a nonzero infinitesimal. Its type has at most
$2^{\aleph_0}$ possibilities by Lemma~\ref{unary}. The projection in these local coordinates
has finite fibers on $Y$ outside a finite set of values
by dimension, and the coordinate in question is nonrealized.
Each coordinate type therefore has only finitely many lifts, by
homogeneity. This proves the bound. Taking a small model containing
the definitions of all the translates gives dfg.
\end{proof}

\begin{prop}\label{one-orbit}
Let a one-dimensional dfg group $D$ act definably on the right on
a definable set $X$. Then $X/D$ is realizable.
\end{prop}

\begin{proof}
We use the orbit argument of \cite[Theorem~4.1]{AGJ}.
Let $p$ be a global type on $D$ witnessing dfg and choose a small
model $M$ defining the action and all left translates of $p$.
For $x\in X$ put $e=xD\in\M^\eq$ and let $q_x$ be the image of
$p$ under $h\mapsto xh$. This is a definable type of dimension at
most one. Take a real code $c$ over $M$ as in Proposition~\ref{codes}.

For $\sigma\in\Aut(\M/M,e)$ write $\sigma x=xh$. Then
$\sigma q_x=q_{xh}$ is the image of $hp$ under $u\mapsto xu$.
The left translates of $p$ are all $M$-definable, so $q_x$ and
hence $c$ have bounded orbit over $M,e$. Thus
\[
 c\in\acl^\eq(M,e),\qquad e\in\dcl^\eq(M,c).
\]
The second assertion holds since $q_x$ concentrates on exactly one
orbit.

The finite set $A$ of conjugates of $c$ over $M,e$ is
interdefinable with $e$ over $M$, since each conjugate determines
the same $e$ by the same formula. By unique factorization the
coefficients of $\prod_{u\in A}(Z_0+u_1Z_1+\cdots+u_mZ_m)$
code $A$ in the field.

Mutual definability gives an $M$-definable partial map from the
orbit sort to a field power with a partial inverse whose composite
fixes $e$. The definable loci where such composites are the identity
cover the orbit sort. By compactness finitely many suffice. Make them
disjoint and embed the finitely many images disjointly in a common
field power.
\end{proof}

\begin{coro}\label{chain-actions}
Let $\{1_G\}=H_0\lhd\cdots\lhd H_s$ be a growth chain in $G$.
Every term has dfg. For every definable right
action of $H_s$ on a definable set $X$, all the spaces $X/H_i$ are
realizable. In particular $G/H_i$ is realizable for every $i$.
\end{coro}

\begin{proof}
Apply Proposition~\ref{one} and closure of dfg under extensions
\cite[Theorem~B.6]{JY-2}. For the second assertion start with $X$.
Since $H_i\lhd H_{i+1}$, the rule
\[
 (xH_i)\cdot(hH_i)=(xh)H_i
\]
gives a right action of $H_{i+1}/H_i$ on $X/H_i$ whose orbit space
is $X/H_{i+1}$. Apply Proposition~\ref{one-orbit} inductively.
For $X=G$ take right multiplication, so the orbits are left cosets.
\end{proof}

\section{Extending growth chains}\label{growth-section}

We extend a chain one dimension at a time. The first step finds
a subgroup in the quotient. The second makes its inverse image
normal without losing dimension.

\subsection{One-dimensional subgroups}

We adapt the bounded gap and stabilizer arguments of
\cite[Sections~4--6]{JY-1}. In this subsection $Q$ is a definable
group with a $\Gamma$-exhaustion $(E_\gamma)_\gamma$ and a definably
compact definable normal subgroup $W$ such that $Q/W$ is commutative.
We only use the inclusion $[Q,Q]\leq W$.

\begin{lemma}\label{gaps}
For every unbounded definable $I\subseteq Q$ and every $\lambda$
there exists $\lambda'>\lambda$ such that
\[
 \{x\in I:x(E_{\lambda'}\setminus E_\lambda)\cap I
                  =\varnothing\}
\]
is bounded.
\end{lemma}

\begin{proof}
Put $A=E_\lambda$ and, for $B=E_{\lambda'}$ with
$\lambda'>\lambda$, denote the displayed set by $D(B)$. Suppose
that every $D(B)$ is unbounded. Take $n$ greater than the dp-rank
of $Q$, which is finite by dp-minimality and subadditivity
\cite{Simon}. We successively choose $B_i$, bounded definable sets
$D_i\subseteq D(B_i)$, and sequences $(c_{ij})_{j<\omega}$ in $D_i$,
for $1\leq i\leq n$.

Choose $B_i$ large enough to contain
\[
 W A^n\prod_{k<i}(D_k^{-1}D_k).
\]
Choose $c_{ij}$ in $D(B_i)$ successively outside the finitely many
previous translates $c_{ij'}A$. This is possible by unboundedness.
By saturation some exhaustion set contains the entire sequence.
Intersect that set with $D(B_i)$ to obtain $D_i$.

Suppose $\prod_{i=1}^n x_i=\prod_{i=1}^n y_i$ with $x_i,y_i\in D_i$.
We prove $x_i^{-1}y_i\in A$ by descending induction on $i$.
Modulo $W$ the difference $x_i^{-1}y_i$ equals the product of the
$y_k^{-1}x_k$ for $k\ne i$. For $k>i$ these differences lie in $A$
by induction and symmetry, and for $k<i$ they lie in $D_k^{-1}D_k$.
Our choice of $B_i$ therefore gives $x_i^{-1}y_i\in B_i$.
Since $x_i\in D(B_i)$ and $y_i\in I$, we get $x_i^{-1}y_i\in A$.

In row $i$ take the definable sets
\[
 D_1\cdots D_{i-1}\,c_{ij}\,D_{i+1}\cdots D_n
 \qquad(j<\omega).
\]
They are pairwise disjoint within each row by the preceding calculation,
whereas any choice of one set from each row has nonempty intersection.
This is a pattern of depth $n$ witnessing dp-rank at least $n$, a
contradiction.
\end{proof}

\begin{prop}\label{growth}
If $Q$ is definably non-compact, it contains a one-dimensional
definably non-compact definable subgroup.
\end{prop}

\begin{proof}
Choose $f(t)\in Q\setminus E_{v(t)}$ definably for $t\ne0$.
Its discontinuity set is finite by generic continuity, so restrict
to a punctured ball $D$ about zero on which $f$ is continuous.
Fix a small model $M$ defining these data.
Take $t\in\bar \M^\times$ with $v(t)>\Gamma_{\M}$ and put
\[
 b=f(t),\qquad p=\tp(b/M),\qquad q=\tp(b/\M).
\]
By Lemma~\ref{unary}, $q$ is $M$-definable.

Every realization $b'$ of $p$ outside all $E_\gamma(\bar \M)$ for
$\gamma\in\Gamma_{\M}$ realizes $q$. Indeed write $b'=f(t')$ with
$t'\equiv_M t$. If $v(t')\leq\gamma$ for some $\gamma\in\Gamma_{\M}$,
then $t'$ lies in a closed annulus in $D$ defined over $\M$.
Its continuous image is definably compact and hence bounded.
Thus $v(t')>\Gamma_{\M}$, so $t'\equiv_{\M} t$ by Lemma~\ref{unary}.

Following \cite{PS,JY-1}, let
\[
 \mu=\bigcap_{\gamma\in\Gamma_{\M}}E_\gamma(\bar \M),\qquad
 P=q(\bar \M),\qquad
 S=\{h\in Q(\M):h\mu P=\mu P\}.
\]
Here $\mu$ is a subgroup normalized by $Q(\M)$, by continuity.
For each $M$-definable $I\in p$ put
\[
 X_I=\{h\in Q(\M):
       I(\bar \M)\cap h E_\gamma(\bar \M)b\ne\varnothing
       \text{ for every }\gamma\in\Gamma_{\M}\}.
\]
Applying the definition of $q$ to $I\cap hE_\gamma z\ne\varnothing$
and then quantifying over $\gamma$ shows that $X_I$ is $M$-definable.
We claim that
\begin{equation}\label{two-intersections}
 S=\bigcap_{I\in p}X_I=\bigcap_\varphi K_\varphi,
\end{equation}
where the $K_\varphi$ are $M$-definable subgroups.
If $h\in S$, then $hb\in\mu P$ and hence $P\cap h\mu b\ne\varnothing$.
Conversely, for $h\in\bigcap_{I\in p}X_I$, saturation in $\bar \M$ gives
$b'\models p$ in $h\mu b$. It escapes every $\M$-bound since $b$
does and $h\mu$ is bounded over $\M$. Thus $b'\in P$ by uniqueness.
Now $h\mu P$ and $\mu P$ meet. Both are orbits under the group
generated by left translations by $\mu$ and $\Aut(\bar \M/\M)$, so they
coincide.

For the other equality, $\mu P$ is type-definable over $\M$ by
compactness. Given a formula $\varphi(z;y)$, let $D_\varphi(k,c)$
mean that $\varphi(kz;c)$ holds throughout $\mu P$. By compactness
this is equivalent to the existence of $\gamma\in\Gamma_{\M}$ such that
\[
  \bigl(\forall u\in E_\gamma\ \varphi(kuz;c)\bigr)\in q.
\]
Thus $D_\varphi$ is $M$-definable. Take $K_\varphi$ to consist of
the $h\in Q(\M)$ satisfying
\[
 \forall k\in Q\ \forall c\
   (D_\varphi(k,c)\longleftrightarrow D_\varphi(kh,c)).
\]
These are subgroups. Preserving all these conditions is equivalent
to preserving $\mu P$, which proves \eqref{two-intersections}.

Every $X_I$ is unbounded. Indeed, fix $\lambda\in\Gamma_{\M}$ and
apply Lemma~\ref{gaps} to $I^{-1}$. Since $b^{-1}\in I^{-1}(\bar \M)$
is outside the bounded exceptional set, symmetry gives
\[
 c\in E_{\lambda'}(\bar \M)\setminus E_\lambda(\bar \M),
 \qquad cb\in I(\bar \M)
\]
for some $\lambda'>\lambda$ in $\Gamma_{\M}$. By Skolem functions
choose $c\in\dcl(\M,b)$, using field representatives of the radii.
Then $\tp(c/\M)$ is definable. The annulus is definably compact
and closed, so $h=\st(c)$ belongs to
$E_{\lambda'}(\M)\setminus E_\lambda(\M)$. Since $c\in h\mu$,
we have $h\in X_I$.
Since $X_{I\cap J}\subseteq X_I\cap X_J$ and $I$ ranges over
$M$-definable sets, saturation in $\M$ gives a point of $S$
outside each $E_\lambda$.

Finally take $I=f(D)$ and consider
\[
 Y=\{(s,yf(s)^{-1}):s\in D,\ y\in I\}\subseteq\M\times Q.
\]
We have $\dim Y\leq2$. For $h\in X_I$ every $\M$-definable basic
neighborhood of $(0,h)$ meets $Y$. Indeed in $\bar \M$ one may take
$s=t$ and $y\in I(\bar \M)\cap hE_\gamma(\bar \M)b$ for a sufficiently
small identity neighborhood $E_\gamma$, and then use elementarity.
Since $0\notin D$, it follows that
\[
 \{0\}\times X_I\subseteq\cl(Y)\setminus Y,
 \qquad \dim X_I\leq1.
\]
By \eqref{two-intersections} and saturation in $\M$, a finite
intersection of the $K_\varphi$ is contained in $X_I$. It contains
the unbounded group $S$, so it is unbounded and has dimension one.
\end{proof}

\subsection{Actions on definably compact groups}

For a dfg group $D$ choose, by inversion, a global type $p$ with
all right translates definable over a common small model. Its
stabilizer $S=\{s\in D:ps=p\}$ has bounded index. Moreover
$S$ lies in every definable subgroup $L$ of finite index in $D$.
Indeed $p$ picks one left coset of $L$, so $a\models p$ and
$s\in S$ give $aL=asL$, hence $s\in L$. Conversely any definable
subgroup containing $S$ has finite index.

\begin{lemma}\label{fixed-kernel}
For every definable homomorphism $\theta:D\to C$ into a definably
compact group, $S\leq\ker\theta$. In particular the image is finite.
\end{lemma}

\begin{proof}
Take $a\models p$ and $s\in S$. By Lemma~\ref{st} and continuity
of right translation,
\[
 \st(\theta(a))=\st(\theta(as))=\st(\theta(a))\theta(s).
\]
Cancellation proves the assertion.
\end{proof}

\begin{coro}\label{core}
Let $D\lhd B\lhd L$ be definable groups, with $D$ dfg and $B/D$
realizable and definably compact. Then
\[
 [D:\Core_L(D)]<\infty,\qquad
 \Core_L(D)=\bigcap_{g\in L}gDg^{-1}.
\]
\end{coro}

\begin{proof}
For each $g\in L$ apply Lemma~\ref{fixed-kernel} to the homomorphism
$d\mapsto g^{-1}dgD$ from $D$ to $B/D$. The same $S$ is contained
in every kernel. Their intersection is the definable subgroup
$\Core_L(D)$.
\end{proof}

\begin{prop}\label{action}
Every definable action of a dfg group $D$ on a definably compact
group $C$ by automorphisms has finite image.
\end{prop}

\begin{proof}
Write $\rho_g$ for the action of $g$, with $\rho_{gh}=\rho_g\rho_h$.
Take $p,S$ as above and $a\models p$. For $x\in C(\M)$ put
\[
 F(x)=\st(\rho_a(x)),\qquad F_-(x)=\st(\rho_{a^{-1}}(x)).
\]
Both maps are definable by Lemma~\ref{st}, since the types of their
arguments arise uniformly from the definitions of $p$. Continuity
of multiplication in $C$ shows that both are homomorphisms.

We show that $B=\ker F$ is finite. Choose an integer $n>\dim D$.
Use the diagonal action on $C^n$ and set
\[
 Y=\{(\bar x,\rho_g(\bar x)):\bar x\in C^n,\ g\in D\}.
\]
Then $\dim\cl(Y)=\dim Y\leq n\dim C+\dim D$.
For $\bar y\in C(\M)^n$ and $\bar b\in B^n$ let
$x_i=\rho_{a^{-1}}(y_i)b_i$. Since
$\rho_a(x_i)=y_i\rho_a(b_i)$, taking standard parts gives
\[
 \bigl((F_-(y_i)b_i)_{i=1}^n,\bar y\bigr)\in\cl(Y).
\]
This defines an injection from $C^n\times B^n$ into $\cl(Y)$.
Hence $n\dim B\leq\dim D$, and $B$ is finite.

For $s\in S$ we have $as\equiv_{\M} a$, so $F(\rho_s(x))=F(x)$.
Thus each $S$-orbit lies in a finite fiber of $F$. Each $D$-orbit
is definable of bounded cardinality, hence finite. The point
stabilizers therefore all contain $S$, so the kernel has finite
index.
\end{proof}

\subsection{Normal endpoints}

If a growth chain ends at $K$ and $K^*\leq K$ is definable of
finite index, intersecting each term with $K^*$ gives a growth
chain of the same length. Each new factor embeds definably with
finite index in the old one, so it remains one-dimensional and
definably non-compact.

\begin{lemma}\label{extension}
Suppose a growth chain ends at $H\lhd V$, where $V$ is a definable
group. Let $H\leq W\lhd V$ be definable, with $W/H$ definably
compact and $V/W$ commutative. The chain extends to one ending at
$K\lhd V$ with $V/K$ definably compact. If $V\lhd G$ and $H\lhd G$
for a definable group $G$, the endpoint can be chosen normal in $G$.
\end{lemma}

\begin{proof}
Work in the real quotient $V/H$ given by Corollary~\ref{chain-actions}.
If it is definably compact we are done. Otherwise
Proposition~\ref{growth} gives a one-dimensional definably non-compact
subgroup $U/H$. It has dfg by Proposition~\ref{one}. Applying
Proposition~\ref{action} to conjugation on $W/H$ gives a definable
finite-index subgroup $U_0/H$ of $U/H$ centralizing $W/H$.
Thus we may append $U_0$ to the chain.

We have
\[
 U_0\lhd WU_0\lhd V.
\]
Indeed $[W,U_0]\leq H\leq U_0$, and $V/W$ is commutative.
The quotient $WU_0/U_0$ is realizable by Corollary~\ref{chain-actions}
and definably compact as an image of $W/H$. Corollary~\ref{core}
therefore gives
\[
 \widetilde H=\Core_V(U_0),\qquad [U_0:\widetilde H]<\infty .
\]
Since $H\lhd V$, we have $H\leq\widetilde H$. We may thus append
$\widetilde H$ in place of $U_0$, preserving the original chain.

Replace $H$ by $\widetilde H$ and $W$ by $W\widetilde H$.
The new quotient $W\widetilde H/\widetilde H$ is a continuous image
of $W/H$, and $V/W\widetilde H$ is commutative. Each repetition increases the
dimension of the endpoint by one, so this process terminates at
$K\lhd V$ with $V/K$ definably compact.

If $V\lhd G$ and the original $H$ is normal in $G$, apply
Corollary~\ref{core} to $K\lhd V\lhd G$. Then $K^*=\Core_G(K)$
has finite index in $K$ and contains the original $H$. Intersect
the chain with $K^*$. This preserves the initial chain and gives a
growth chain by the preceding observation. The quotient $V/K^*$
is realizable and maps onto $V/K$ with finite kernel, so it is
definably compact.
\end{proof}

\section{The dfg--fsg decomposition}\label{decomp-section}

We use the adjoint homomorphism to reduce the proof to linear
groups. An invariant measure on projective space will provide
a definably compact quotient without comparing definable and
Zariski dimensions. We take Zariski closures over an algebraic
closure of $\M$, inside the ambient algebraic group.

\subsection{Definably amenable linear groups}

\begin{lemma}\label{projective}
Let $V$ be a nonzero finite-dimensional vector space over $\M$.
Suppose that $L\leq\GL(V)$ is a definably amenable definable group,
$\Zcl(L)$ is connected, and $L$ acts irreducibly on $V$ over $\M$.
Then the matrices of the action of $L$ on $\End(V)$ by conjugation
are bounded.
\end{lemma}

\begin{proof}
Fix a basis and put $d=\dim V$. Push a left-invariant measure on $L$
to a probability measure $\nu$ on the definable subsets of $\PP(V)$
by an orbit map. This measure is $L$-invariant. For a row vector
$\ell$ with $v(\ell)=0$ and $\gamma>0$ put
\[
 N_\gamma(\ell)=
 \{[x]\in\PP(V):v(\ell x)\geq\gamma+v(x)\}.
\]
It is clopen, as is seen in the finitely many normalized projective
charts.

Choose $h_1,\ldots,h_{2d}\in L$ so that any $d$ rows $\ell h_i^{-1}$
are independent. Indeed the dual orbit spans $V^*$ by irreducibility.
Its Zariski closure is irreducible since $\Zcl(L)$ is connected.
Thus no finite union of proper subspaces covers the orbit,
which allows the successive choices.

Any $d$ corresponding projective hyperplanes have empty intersection.
By definable compactness, for large $\gamma$ no $d$ sets
$h_iN_\gamma(\ell)$ meet. The existence of such $h_i$ is open in
$\ell$ for fixed $\gamma$, as $v(\ell'-\ell)\geq\gamma$ implies
$N_\gamma(\ell')=N_\gamma(\ell)$. These open sets increase to the
definably compact set of rows of valuation zero. Thus one $\gamma$
works for all rows, and invariance gives
\[
  2d\,\nu(N_\gamma(\ell))\leq d-1.
\]

For $g\in L$ choose scalars $a,b$ such that $P=ag$ and $R=bg^{-1}$
have integral entries and each has a unit entry. Choose rows $\ell$
of $P$ and $m$ of $R$ of valuation zero. If $v(ab)>2\gamma$, then
for $[x]\notin N_\gamma(\ell)$ we have
\[
 v(Px)\leq v(\ell x)<\gamma+v(x),\qquad
 v(mPx)\geq v(ab)+v(x)>\gamma+v(Px),
\]
where the second inequality uses $RP=abI$. Hence $g$ maps the
complement of $N_\gamma(\ell)$ into $N_\gamma(m)$. This contradicts
invariance since each neighborhood has measure less than $1/2$.
Thus $v(ab)\leq2\gamma$. All entries of the matrix of
$X\mapsto gXg^{-1}=(ab)^{-1}PXR$ have valuation at least $-2\gamma$,
as required.
\end{proof}

\begin{prop}\label{linear}
Let $L\leq\GL_n(\M)$ be definable and definably amenable.
There is a definable normal subgroup $L_0$ of finite index in $L$
and a series
\[
 1=R_s\leq R_{s-1}\leq\cdots\leq R_0\leq L_0
\]
of definable normal subgroups of $L_0$ such that each $R_j/R_{j+1}$
is commutative and $L_0/R_0$ is realizable and definably compact.
\end{prop}

\begin{proof}
Let $\mathbf L=\Zcl(L)$ and $L_0=L\cap\mathbf L^\circ(\M)$.
The identity component is defined over $\M$ and $L_0$ is Zariski
dense in it, since the components are open and closed in $\mathbf L$.
The group $L_0$ is normal of finite index and is definably amenable
by restriction and normalization of the invariant measure.

Choose an $L_0$-invariant flag $0=V_0<\cdots<V_s=\M^n$ with
irreducible factors $W_i=V_i/V_{i-1}$. Its stabilizer is Zariski
closed, so the flag is preserved by $\mathbf L^\circ$. Each image on
$W_i$ thus has connected Zariski closure and is definably amenable.
By Lemma~\ref{projective} the product of the conjugation actions
\[
 \theta:L_0\longrightarrow\prod_i\GL(\End(W_i))
\]
has bounded image, including inverses. This definable subgroup is
closed, hence definably compact in the affine embedding
$g\mapsto(g,g^{-1})$.

Put $R_0=\ker\theta$. Its action on each $W_i$ is scalar, since only
scalar matrices commute with all endomorphisms. For $1\leq j\leq s$
put
\[
 R_j=\{g\in R_0:(g-I)V_i\subseteq V_{i-j}\ \text{for all }1\leq i\leq s\},
\]
where $V_k=0$ for $k\leq0$. These subgroups are normal in $L_0$.
The scalar actions give $[R_0,R_0]\leq R_1$. For $j\geq1$ the map
sending $g\in R_j$ to the tuple of maps induced by $g-I$ from
$V_i/V_{i-1}$ to $V_{i-j}/V_{i-j-1}$ is additive under multiplication,
since $(g-I)(h-I)$ lowers the flag by at least $2j$. Its kernel
is $R_{j+1}$ for $j<s$. Finally $R_s=1$.
\end{proof}

\subsection{Construction of the decomposition}

\begin{proof}[Proof of Theorem~\ref{main}]
First work in $\M$, allowing additional parameters. A finite group
has the asserted decomposition with $H=1$, so assume $\dim G>0$.
Let $\Ad:G\to L=\Ad(G)$ be as in Proposition~\ref{adjoint} and
put $A=\ker\Ad$. The group $L$ is definably amenable. Use
Proposition~\ref{linear} and put $G_0=\Ad^{-1}(L_0)$. Taking
inverse images of its series gives
\[
 A=B_0\leq B_1\leq\cdots\leq B_s\leq G_0,
 \qquad B_i=\Ad^{-1}(R_{s-i}).
\]
Each $B_i$ is normal in $G_0$, every $B_{i+1}/B_i$ is commutative,
and $G_0/B_s$ is realizable and definably compact.

Apply Lemma~\ref{extension} to the trivial chain in $Z(A)$ with
$W=1$ and ambient group $G_0$. This gives an endpoint $D_0\lhd G_0$
with $Z(A)/D_0$ definably compact. The same holds for $B_0/D_0$
since $[A:Z(A)]$ is finite.

Given an endpoint $D_i\lhd G_0$ in $B_i$ with $B_i/D_i$ definably
compact, apply Lemma~\ref{extension} with
$(H,W,V)=(D_i,B_i,B_{i+1})$ and ambient group $G_0$.
This gives $D_{i+1}$ with the same properties at the next stage.
At the end $K=D_s$ is normal in $G_0$ and $G_0/K$ is definably
compact by transitivity along $K\leq B_s\leq G_0$.

By Corollary~\ref{core}, $H=\Core_G(K)$ has finite index in $K$.
Intersect the chain with $H$ as in Lemma~\ref{extension}. Then $H$
has dfg and $C=G/H$ is realizable by Corollary~\ref{chain-actions}.
The two finite indices $[G:G_0]$ and $[K:H]$ give definable
compactness of $C$ by \eqref{bounded-cosets}, hence fsg by
Theorem~\ref{allcompact}. Every dfg subgroup $D$ has finite image
in $C$ by Lemma~\ref{fixed-kernel}, so $D\leq^*H$.

For fixed formulas, the existence of a growth chain with normal
endpoint, its successive quotient maps and a definably compact
real quotient by the endpoint is first order by definability of
dimension and Lemma~\ref{compact-families}. Thus the witnesses
can be chosen over $M$. The preceding conclusions hold for every
such choice.
\end{proof}

\begin{coro}\label{dfg-character}
A definable group $D$ has dfg if and only if it has a growth chain
ending at a normal subgroup of finite index.
\end{coro}

\begin{proof}
A dfg group is definably amenable. Apply Theorem~\ref{main} with
$D=G$ for necessity. Conversely the endpoint has dfg by
Corollary~\ref{chain-actions}, and so does its finite extension.
\end{proof}

\begin{proof}[Proof of Theorem~\ref{orbit-main}]
For a definable right action of $D$ on $X$, take a finite-index
normal endpoint $H$ given by Corollary~\ref{dfg-character}.
Corollary~\ref{chain-actions} realizes $X/H$ in field coordinates.
The remaining orbits of $D/H$ on $X/H$ have uniformly bounded finite
size and are coded by the polynomial construction in the proof of
Proposition~\ref{one-orbit}, recording the size as well. A left
action is treated by inversion.
\end{proof}

\section{dfg subgroups and homogeneous spaces}\label{distribution}

\subsection{Intersections and finite orbits}

\begin{prop}\label{intersections}
Let $G$ be definable.
\begin{enumerate}
\item If $D\leq G$ is definable with dfg and $E\leq D$ is definable,
then $E$ has dfg if and only if $D/E$ is realizable.
\item The intersection of two definable dfg subgroups of $G$ has dfg.
If $D\leq G$ has dfg and $\dim D=\dim G$, then $[G:D]<\infty$.
\item The intersection of a nonempty definable family of dfg
subgroups of $G$ is a finite intersection and has dfg.
\end{enumerate}
\end{prop}

\begin{proof}
For (i), one implication follows from Theorem~\ref{orbit-main}.
Conversely, take a definable section $s:D/E\to D$ and put
\[
 u(x)=s(xE)^{-1}x .
\]
Then $u(xe)=u(x)e$ for $e\in E$. Pushing forward a global type
witnessing dfg for right translations gives such a type on $E$,
after adding the parameters of $u$ to the small model.

For dfg subgroups $D_1,D_2$, the space $D_1/(D_1\cap D_2)$
identifies with the $D_1$-orbit of $1_G D_2$ in $G/D_2$, which is
realizable. Now apply (i). The index assertion follows since $G/D$
is realizable and has dimension $\dim G-\dim D$.

For (iii) consider a definable family $(D_t)_t$ in $\M$.
Choose a nonempty finite intersection $D$ of least dimension.
Then $[D:D\cap D_t]<\infty$ for all $t$ by (ii). The right
stabilizer of a type witnessing dfg on $D$ lies in every $D\cap D_t$,
as observed before Lemma~\ref{fixed-kernel}. Thus $\bigcap_t D_t$
is definable of bounded, hence finite, index in $D$. One member
excludes each of the remaining cosets. This proves (iii) by (ii).
\end{proof}

In particular dfg is preserved in both directions under finite
index. For subgroups use (i) and realizability of finite coset
spaces. For overgroups take the normal core and use closure under
extensions.

\begin{lemma}\label{finite-orbit}
Suppose $G/E$ is definably compact. For every definable dfg
subgroup $D\leq G$ the action of $D$ on $G/E$ has a finite orbit.
Equivalently, $D\leq^*gEg^{-1}$ for some $g\in G$.
\end{lemma}

\begin{proof}
Write $G=XE$ with $X$ definably compact by \eqref{bounded-cosets}. By definable Skolem functions choose
$u:G\to X$ with $u(x)E=xE$. Let $a$ realize a global type $p$
witnessing dfg on $D$ and put $g=\st(u(a))$ by Lemma~\ref{st}.
For $s\in D(\M)$ with $sp=p$ we have $\st(u(sa))=g$ and
\[
 u(sa)^{-1}s u(a)\in E(\bar \M).
\]
Since $E$ is closed, taking standard parts gives $g^{-1}sg\in E$.
Thus the stabilizer of $gE$ contains the stabilizer of $p$ and
has finite index in $D$. If the data are defined over $M$, the
existence of such a $g$ with the resulting finite index bound is
first order, so $g$ can be chosen in $G(M)$.
\end{proof}

\subsection{Existence of a definably compact homogeneous space}

It suffices to find a definably amenable subgroup with definably
compact homogeneous space. We do this by passing to a semisimple
quotient of the Zariski closure of the adjoint image.

\begin{lemma}\label{semisimple-open}
Let $\mathbf S$ be a connected adjoint semisimple algebraic group
over $\M$. Every Zariski dense definable subgroup
$L\leq\mathbf S(\M)$ is open.
\end{lemma}

\begin{proof}
Write $\mathbf S=\prod_i\mathbf S_i$ as a product of its
$\M$-simple factors. In characteristic zero their Lie algebras
are simple over $\M$ and give the simple ideals of
$\operatorname{Lie}(\mathbf S)$ \cite{Milne}.
Let $W$ be the span of the velocities at zero of definable strictly
differentiable curves in $L$ through the identity. Conjugation
preserves this space for every element of $L$, hence for
$\mathbf S$ by Zariski density. Differentiating gives that $W$
is an ideal.

For each $i$, some matrix coordinate on $\mathbf S_i$ has infinite
image on $L$, by density. Its image contains an open ball. Choose
a definable section from this ball into $L$ and take a point of
strict differentiability on an open subball
\cite[Theorem~5.15]{Johnson}. The derivative of the selected
coordinate is $1$. Translating the curve to the identity gives a
velocity with nonzero projection to $\operatorname{Lie}(\mathbf S_i)$.
Thus $W=\operatorname{Lie}(\mathbf S)$.

Choose curves whose velocities form a basis and multiply them with
independent arguments. This map has invertible differential at zero
in local coordinates on the smooth group $\mathbf S$. Such
coordinates are obtained by the implicit function theorem at the
identity. The inverse function theorem \cite[Theorem~5.19]{Johnson}
now gives an identity neighborhood in $L$.
\end{proof}

For this construction we may pass to a saturated elementary extension and
assume that $(\M,k)\equiv(F,\Q_p)$ as pairs of valued fields.
Indeed the pair theory and the elementary diagram of our structure
have the same complete theory in the common valued-field language,
so Robinson's joint consistency theorem applies. Thus $\M/k$ is
finite and $k\models\operatorname{Th}(\Q_p)$. The auxiliary field
$k$ is used only in the following lemma. Definability elsewhere
always refers to the language of $T$.
Boundedness refers to a closed affine embedding.

\begin{lemma}\label{pure-facts}
Let $\mathbf S$ be a connected adjoint $\M$-simple algebraic group.
\begin{enumerate}
\item Every unbounded open subgroup of $\mathbf S(\M)$ contains
an open abstractly simple subgroup of finite index in
$\mathbf S(\M)$.
\item There is a solvable subgroup $T_0\leq\mathbf S(\M)$ and a
bounded set $X$ with $\mathbf S(\M)=XT_0$.
\end{enumerate}
Neither $T_0$ nor $X$ needs to be definable.
\end{lemma}

\begin{proof}
For a connected adjoint $k$-simple group $\mathbf S$ over $k$,
unboundedness implies isotropy by \cite[Corollary~2.15]{PYZ}.
Every unbounded open subgroup then contains $\mathbf S(k)^+$,
the subgroup generated by the $k$-points of the unipotent radicals
of the $k$-parabolics. It is definable of finite index, hence open,
and abstractly simple by adjointness and the simplicity theorem of
Tits \cite[Fact~3.12 and Corollary~3.15]{PYZ}.
For (ii) use the $k$-points of a maximal $k$-split solvable
subgroup and apply \cite[Lemma~8.14]{PYZ} and \eqref{bounded-cosets}
in the pure field.

Apply this to $\operatorname{Res}_{\M/k}\mathbf S$, which is adjoint
and $k$-simple. Indeed its geometric simple factors are those of
the conjugates of $\mathbf S$ and form a single Galois orbit
\cite{Milne}. Its $k$-points identify with $\mathbf S(\M)$ as a
topological group, preserving boundedness in both directions.
In a field basis the equivalence of the two coordinate bounds
transfers from $(F,\Q_p)$.
\end{proof}

\begin{prop}\label{existence}
Every definable group $G$ admits a growth chain with endpoint $H$
such that $G/H$ is definably compact.
\end{prop}

\begin{proof}
If $V\leq G$ is definable and definably amenable with $G/V$
definably compact, Theorem~\ref{main} applied to $V$ and
\eqref{bounded-cosets} give the result. We construct such a $V$
for $\dim G>0$, the finite case being immediate.

Use Proposition~\ref{adjoint} and let $\mathbf L=\Zcl(\Ad(G))$.
Take $G_0=\Ad^{-1}(\mathbf L^\circ(\M))$, of finite index in $G$.
Quotient $\mathbf L^\circ$ by its solvable radical and then by the
center of the resulting semisimple group. This gives an algebraic
homomorphism with solvable kernel onto a connected adjoint semisimple
group $\mathbf S=\prod_i\mathbf S_i$. Write
\[
  \theta:G_0\longrightarrow\mathbf S(\M),\qquad L=\theta(G_0)
\]
for the composite with $\Ad$ and its image. The kernel of $\theta$
is amenable as an abstract group, being an extension of a solvable
group by a group with center of finite index. Since $\Ad(G_0)$
is Zariski dense in $\mathbf L^\circ$, Lemma~\ref{semisimple-open}
gives that $L$ is open.

Each projection $L_i$ of $L$ is open. Let $I$ consist of the indices
where $L_i$ is unbounded. For $i\in I$ let $P_i\leq L_i$ be as in
Lemma~\ref{pure-facts}(i), viewed also as a subgroup supported on
the $i$th factor. Then $L\cap P_i$ is normal in $P_i$, since each
element of $P_i$ lifts under $L\to L_i$ to an element inducing
the same conjugation on this factor. It is open in $P_i$, hence infinite.
By simplicity $P_i\leq L$.

Choose $T_i$ as in Lemma~\ref{pure-facts}(ii) for $i\in I$.
Replacing $T_i$ by $T_i\cap P_i$ preserves the covering property,
since the index is finite. Thus
\[
  T_*=\prod_{i\in I}(T_i\cap P_i)\leq L
\]
is solvable and a bounded subset of $L$ meets every left coset
of $T_*$. Indeed we can adjust each coordinate in $I$ independently
by right multiplication, and all other projections are bounded.

Although $T_*$ need not be definable, $\mathbf B=\Zcl(T_*)$ is
defined over $\M$ and is solvable, since the derived word identities
persist under Zariski closure. Intersecting the closed subgroup $L$
with a sufficiently large closed ball gives a definably compact
set meeting every left coset of $L\cap\mathbf B(\M)$. Thus
$V=\theta^{-1}(\mathbf B(\M))$ has definably compact homogeneous
space in $G_0$, hence in $G$, by \eqref{bounded-cosets}. It is
amenable as an abstract group, being an extension of a solvable
group by $\ker\theta$.

The growth chain, its successive quotient maps and the realization
of $G/H$ from Corollary~\ref{chain-actions} satisfy first-order
conditions, including \eqref{bounded-cosets}. Their witnesses
therefore descend to any model defining $G$.
\end{proof}

In particular we obtain the following extension of the
one-dimensional subgroup theorem of Johnson and Yao \cite{JY-3}.

\begin{coro}\label{noncompact}
Every definably non-compact group contains a one-dimensional
definably non-compact definable subgroup with dfg.
\end{coro}

\begin{proof}
The chain in Proposition~\ref{existence} has positive length,
since otherwise $G/\{1_G\}$ would be definably compact. Take its
first nontrivial term and apply Proposition~\ref{one}.
\end{proof}

\subsection{Components and exact sequences}

\begin{proof}[Proof of Theorem~\ref{components-main}]
By Proposition~\ref{existence} and Corollary~\ref{chain-actions},
there is a dfg subgroup $K$ with $G/K$ definably compact, over
any model defining $G$. For any such $K$, Lemma~\ref{finite-orbit}
gives $D\leq^*gKg^{-1}$ for every dfg subgroup $D$ and some
$g$ depending on $D$. Hence $\dim D\leq\dim K$, proving (c)
$\Rightarrow$ (a).

If $\dim H=r(G)$ and $H\leq^*D$ with $D$ dfg, then
$\dim(H\cap D)=\dim H=\dim D$. By Proposition~\ref{intersections}(ii),
$D\leq^*H$, giving (a) $\Rightarrow$ (b). Under (b), the inclusion
$H\leq^*gKg^{-1}$ gives commensurability. By \eqref{bounded-cosets}
definable compactness of the homogeneous space is unchanged under
conjugation and passing to finite-index subgroups, so $G/H$ is
definably compact. This proves (i), and (ii) follows from the same
finite-orbit argument.

For (iii), $\theta(H)$ has dfg, as does $A\cap H$ by
Proposition~\ref{intersections}(i) since
$H/(A\cap H)\simeq\theta(H)$. Write $G=XH$ with $X$ definably
compact. Then $B=\theta(X)\theta(H)$, so $\theta(H)$ is a component.
Since $\theta(H)$ is closed, $\theta(X)\cap\theta(H)$ is definably
compact. By openness of $\theta|_H$ it lies in $\theta(Y)$ for
some definably compact $Y\subseteq H$. For $xh\in A$ with $x\in X$
and $h\in H$, choose $y\in Y$ with $\theta(y)=\theta(x)$. Then
$xy^{-1}\in A$ and $yh\in A\cap H$, proving
\[
 A=(XY^{-1}\cap A)(A\cap H).
\]
The first factor is definably compact, so $A\cap H$ is a component.
Additivity follows by taking dimensions in $H$.
\end{proof}

\begin{coro}\label{containment}
For any definable $E\leq G$, the following are equivalent.
\begin{enumerate}
\item $G/E$ is definably compact.
\item $E$ contains a dfg component of $G$.
\item $r(E)=r(G)$.
\end{enumerate}
\end{coro}

\begin{proof}
If $G/E$ is definably compact and $D$ is a component of $E$, then
$E/D$ and hence $G/D$ are definably compact. Thus $D$ is a component
of $G$. Conversely, if $E$ contains a component $D$ of $G$, then
$G/E$ is a continuous image of $G/D$. The equivalence of (ii) and
(iii) follows from the definition of $r$.
\end{proof}

\begin{coro}\label{normal-components}
If $G$ is definably amenable, any two dfg components are
commensurable. Its normal dfg components are precisely the kernels
of definable dfg--fsg decompositions.
\end{coro}

\begin{proof}
Use Theorem~\ref{components-main}(ii) with the normal component
given by Theorem~\ref{main}. For any normal dfg subgroup $H$ the
quotient $G/H$ is realizable by Theorem~\ref{orbit-main}. By
Theorems~\ref{components-main}(i) and~\ref{allcompact}, $H$ is a
component if and only if $G/H$ has fsg.
\end{proof}

\begin{example}
Conjugation in Theorem~\ref{components-main}(ii) is necessary.
In $G=\mathrm{SL}_2(\M)$ the upper triangular subgroup $H$ has dfg,
since its unipotent radical and the quotient by that radical are
isomorphic to $(\M,+)$ and $\M^\times$, respectively. Both have
dfg by Proposition~\ref{one}. Moreover $G=\mathrm{SL}_2(\Ocal)H$,
since every line in $\M^2$ has a generator in $\Ocal^2$ with a
unit coordinate, which extends to a determinant-one basis.
Thus $H$ is a component by Theorem~\ref{components-main}(i). The opposite
triangular subgroup is conjugate to $H$, but their intersection
is the diagonal torus, of infinite index in both.
\end{example}

\section{Commensurators and uniformity}\label{last-section}

For a definable subgroup $H$ of $G$ put
\[
 \operatorname{Comm}_G(H)
   =\{g\in G:H\text{ and }gHg^{-1}\text{ are commensurable}\}.
\]
This is a subgroup by transitivity of commensurability. The next
result extends the normalizer description of \cite[Section~9]{PYZ}.

\begin{prop}\label{normalizers}
Let $H$ be a dfg component of $G$ and let
$B=\operatorname{Comm}_G(H)$.
\begin{enumerate}
\item $\Core_G(H)$ has dfg. Every definable normal dfg subgroup of
$G$ is almost contained in $\Core_G(H)$.
\item $B$ is definable. For $K=\Core_B(H)$ we have
$[H:K]<\infty$ and
\[
 B=N_G(K)=N_G(H^0)=N_G(B).
\]
The quotient $B/K$ is realizable and definably compact.
\item The commensurators of all dfg components are conjugate.
$B$ is the largest definably amenable definable subgroup
of $G$ containing $H$.
\end{enumerate}
\end{prop}

\begin{proof}
Proposition~\ref{intersections} expresses $\Core_G(H)$ as a finite
intersection of conjugates and gives dfg. A normal dfg subgroup
is almost contained in one conjugate by Theorem~\ref{components-main}
and hence in all of them. This proves (i).

By Proposition~\ref{intersections}, membership in $B$ is equivalent
to $\dim(H\cap gHg^{-1})=\dim H$. Thus $B$ is definable. Applying
the finite intersection assertion inside $B$ gives $[H:K]<\infty$.
Consequently $B=N_G(K)$, since normalizing $K$ implies
commensurating $H$. Commensurable definable subgroups have the
same connected component $H^0$. Conversely $H^0$ has bounded index
in $H$, as it contains the right stabilizer used in
Lemma~\ref{fixed-kernel}. Thus if $g$ normalizes $H^0$, the definable
intersection $H\cap gHg^{-1}$ has bounded, hence finite, index in
both groups. This proves $B=N_G(H^0)$.

As $[H:K]<\infty$ and $H\leq B\leq G$, both $K$ and $H$ are
components of $B$. Thus $B/K$ is realizable and definably compact,
so it has fsg by Theorem~\ref{allcompact}. Since $K$ has dfg,
$B$ is definably amenable by \cite[Lemma~4.4(ii)]{CP}.
If $g$ normalizes $B$, then $gHg^{-1}$ and $H$ are components of
$B$, hence commensurable by Corollary~\ref{normal-components}.
Thus $N_G(B)=B$.

Commensurable subgroups have the same commensurator. Thus conjugacy
in (iii) follows from Theorem~\ref{components-main}(ii).
If $H\leq D\leq G$ and $D$ is definably amenable, then $H$ and
all its $D$-conjugates are components of $D$. They are commensurable
by Corollary~\ref{normal-components}, giving $D\leq B$.
\end{proof}

\begin{coro}\label{standard}
For a dfg component $H$ of $G$, the following are equivalent.
\begin{enumerate}
\item $G$ is definably amenable.
\item $G$ has a normal dfg component.
\item $N_G(H^0)=G$.
\end{enumerate}
\end{coro}

\begin{proof}
Theorem~\ref{main} gives (i) $\Rightarrow$ (ii). A normal component
has commensurator $G$, so (ii) implies (iii) by conjugacy of
commensurators. The last implication follows from
Proposition~\ref{normalizers}(iii).
\end{proof}

\begin{coro}\label{families}
Let $(G_a)_{a\in P}$ be a definable family over $M\models T$.
\begin{enumerate}
\item One can choose dfg components $H_a$ and realizations of
$G_a/H_a$ uniformly over $M$. In particular $r(G_a)$ is definable in $a$.
\item The loci of dfg, fsg and definable amenability are $M$-definable.
For a definable family of subgroups $D_a\leq G_a$, being a dfg
component is a definable condition.
\item On the definably amenable locus the sequences in
Theorem~\ref{main} can be chosen uniformly over $M$.
\end{enumerate}
\end{coro}

\begin{proof}
For fixed formulas, the conditions in Proposition~\ref{existence}
on a growth chain and the realization of its definably compact homogeneous
space are first order. Quantifying the auxiliary parameters gives
a definable cover of $P$ as the formulas vary. By compactness finitely
many choices suffice. Use the first applicable choice and select
witnesses over $M$ by Skolem functions, padding the target coordinates
with zeros as needed. The endpoints $H_a$ are components by
Theorem~\ref{components-main}, so $r(G_a)=\dim H_a$.

By Proposition~\ref{intersections}(ii) and closure under finite
extensions, $G_a$ has dfg exactly when $r(G_a)=\dim G_a$.
This also tests dfg for $D_a$, which is a component precisely
when it has dfg and dimension $r(G_a)$. The fsg locus is definable
by Theorem~\ref{allcompact} and Lemma~\ref{compact-families}.
By Corollary~\ref{standard} and Proposition~\ref{normalizers},
definable amenability is equivalent to
\[
  \dim(H_a\cap gH_ag^{-1})=\dim H_a\quad\text{for all }g\in G_a.
\]
Finally repeat the selection in (i) on this definable locus,
requiring the endpoint to be normal. Theorem~\ref{main} supplies
the witnesses, and Theorem~\ref{allcompact} gives fsg of the quotients.
\end{proof}

Definability of the dfg locus also lets us apply
Proposition~\ref{intersections}(iii) to a family given in any model.
The hypothesis passes to the monster, and a finite intersection
witness descends by elementarity.

\section*{Declaration of AI Use}

The research questions and the general approach of this
article arose from the author's previous work on groups
definable in $p$-adically closed fields. ChatGPT (OpenAI)
was used extensively in the course of this research,
including in the development of new proof strategies
and the construction of several key arguments.

In particular, ChatGPT provided substantial assistance in
developing the congruence filtration argument in Section~3,
the coding of one-dimensional definable types in Section~4,
and the argument concerning definable actions of dfg groups
on definably compact groups in Section~5.
It also assisted in adapting existing methods from the
$p$-adic setting to the $P$-minimal setting and in preparing
the manuscript.

In several instances, ChatGPT was able to develop substantial mathematical arguments without further guidance from the author.
In the author's view, ChatGPT's mathematical contributions
to this work would clearly warrant authorship.

\end{document}